\documentclass[11pt]{article}
\usepackage[letterpaper,hmargin=0.94in,vmargin=0.83in]{geometry}
\usepackage{amsmath,amssymb,amsthm,booktabs,tikz,xcolor,hyperref}
\definecolor{wine}{RGB}{124,38,59}
\definecolor{teal}{RGB}{0,107,109}
\definecolor{slate}{RGB}{69,87,121}
\hypersetup{colorlinks=true,linkcolor=wine,citecolor=wine,urlcolor=wine,pdftitle={Spurious Long-Time Statistics at Vanishing Courant Number Despite Finite-Time Convergence and Uniform-in-Time Bounds}}
\newtheorem{theorem}{Theorem}
\newtheorem{proposition}[theorem]{Proposition}
\theoremstyle{remark}\newtheorem{remark}[theorem]{Remark}
\newcommand{\T}{\mathbb T}
\newcommand{\re}{\operatorname{Re}}
\newcommand{\ee}{\mathrm e}
\newcommand{\ii}{\mathrm i}
\newcommand{\norm}[1]{\lVert #1\rVert}
\newcommand{\avg}{\mathcal M}
\newcommand{\ex}{\mathbf e_x}
\newcommand{\ey}{\mathbf e_y}
\begin{document}
\begin{center}
{\Large\bfseries Spurious Long-Time Statistics at Vanishing Courant Number\par Despite Finite-Time Convergence and Uniform-in-Time $L^2$ Bounds\par}\vspace{6pt}
{\large A counterexample for advection--diffusion and 2D magnetohydrodynamics\par}
{Xiaoming Wang and Haoxuan Xu\par
Eastern Institute of Technology\par}
\end{center}
\begin{abstract}
We construct a numerical scheme for which the computed time average
of a fixed resolved observable converges to an incorrect value under
simultaneous grid refinement and observation-time doubling.
The example is a splitting approximation of a forced advection--diffusion equation with a globally exponentially attracting equilibrium. The scheme converges on every fixed time interval, possesses an $L^2$ absorbing ball with radius independent of the initial data and the grid, and has exactly the same equilibrium as the PDE. Nevertheless, for the projections of one analytic initial field and the step law $\tau=4N^{-4/3}$, the average of a fixed first-harmonic observable over $[0,N]$ converges to $101/580$ instead of $1/5$. The relative error tends to $15/116$, although the advective Courant number tends to zero. A late-window average has relative error tending to $4/29$. The mechanism is an interaction of transport amplification, common energy normalization, and weak damping at the Fourier cutoff. An explicit two-mode invariant circle explains how the cutoff mode biases a resolved harmonic. The scheme extends to two-dimensional incompressible viscous, resistive MHD with a constant magnetic background, retaining a grid-independent absorbing ball and finite-time convergence for general smooth data. On an invariant subspace of aligned shears, the same erroneous statistic follows by exact reduction.
Thus finite-time convergence and a grid-independent $L^2$ absorbing
ball do not suffice to guarantee correct long-time averages,
even for a fixed resolved observable.
\end{abstract}

\section{Introduction}\label{sec:intro}
Long-time statistical properties are important quantities of interest in the numerical simulation of dissipative systems. In fluid applications, the quantities to be computed often include averages of energy, transport, and resolved components of the velocity or magnetic field. The statistical description of turbulent flows is developed systematically in the classical monographs of Monin and Yaglom~\cite{my}; for two-dimensional fluid and magnetohydrodynamic turbulence, see the review of Kraichnan and Montgomery~\cite{km}. Reliable computation of such quantities requires relating numerical long-time statistics to those of the underlying equations.

Statistical accuracy is distinct from trajectory accuracy at the same physical time. For example, a small error in the speed of a traveling wave can accumulate into an order-one phase error, while averages over its spatial phases remain unchanged. The propagating structures computed by Falkovich and Vladimirova~\cite{fv} provide a specific fluid example in which propagation speed is itself an output of the simulation.

The approximation of a statistical quantity requires a justification of its own. A natural computational test is to increase the spatial resolution and the observation time simultaneously. The longer run permits additional transients to decay and provides a longer record for averaging; the finer grid resolves additional spatial scales. Suppose that the computed averages converge under this test. We naturally wonder if this implies the reliability of the computed long time statistics.  In particular, we ask the question of whether such convergence is sufficient when the numerical scheme converges on finite time intervals, preserves the equilibrium of the original equation, and inherits an absorbing ball whose radius is independent of the grid.

The purpose of this note is to give a counterexample. We consider a forced linear advection--diffusion equation whose unique equilibrium attracts every solution exponentially. Its approximation is nonlinear because the transport step is normalized to preserve the incoming $L^2$ norm. Rescaling a step to restore a quadratic invariant is common in practice, for instance in projection methods~\cite{hlw} and relaxation Runge--Kutta methods~\cite{ketcheson}. Scalar-auxiliary-variable schemes similarly couple all modes through a single global scalar. The normalization used here is a simplified member of this family. This normalization is followed by a dissipative diffusion step and a forcing increment chosen to preserve the equilibrium. We verify the following properties of the resulting scheme:
\begin{enumerate}
\item convergence on each fixed time interval, uniformly for initial data in compact subsets of $L^2$;
\item an $L^2$ absorbing ball with radius independent of the initial data and the spatial resolution;
\item preservation of the unique PDE equilibrium, with no additional numerical fixed points;\footnote{This equilibrium is, however, linearly unstable for the scheme along the cutoff mode.}
\item a vanishing advective Courant number $C\tau/\delta$ along the refinement considered here.\footnote{The refinement rule $\tau N^{4/3}=4$ is reminiscent of the natural stability scale of explicit two-stage Runge-Kutta transport~\cite{bef}.}
\end{enumerate}
Despite these properties, a time average of the first cosine coefficient converges to the wrong value as the Fourier cutoff and the final time double together. The initial fields are projections of one fixed analytic function. Neither the observable nor the analytic datum is changed during refinement.
The counterexample concerns the sufficiency of these properties
as a general criterion; it does not establish failure of any
particular existing numerical method.

The error arises through a specific interaction of the three substeps. Explicit midpoint transport has a small amplitude gain. At the cutoff, this gain exceeds the damping supplied by the chosen consistent diffusion operator. The common normalization prevents growth of the total energy but transfers the effect of the cutoff disturbance to the first harmonic. An invariant circle supported on the first and cutoff modes makes this mechanism transparent. For an analytic datum, the cutoff seed is exponentially small in the resolution, so its onset time grows linearly with that resolution. This allows both the transient contribution and the late-time contribution to the computed mean to be determined. The construction does not attribute the failure to the diffusion stencil alone: replacing midpoint transport by exact transport, with the forcing balance adjusted accordingly, eliminates the first-mode bias while retaining that stencil.
This example shows that finite-time convergence and a grid-independent
$L^2$ absorbing ball do not, by themselves, guarantee correct
long-time statistics. Additional sufficient conditions are available:
the frameworks in~\cite{wang2010,wang} establish convergence of
stationary statistical properties under compactness and suitable
uniform approximation hypotheses. The present construction
illustrates why boundedness in the phase space cannot simply
replace these stronger hypotheses.

Spurious numerical dynamics have a substantial history. Stuart~\cite{stuart} and Iserles, Peplow and Stuart~\cite{ips} studied spurious periodic solutions and invariant curves of time discretizations. Yee, Sweby and Griffiths~\cite{ysg} discussed their implications for computational fluid dynamics. Elliott and Stuart~\cite{es} established discrete absorbing sets and analyzed spurious steady states for dissipative parabolic problems. The present example combines a common analytic datum, a fixed resolved observable, equilibrium preservation, and an explicitly specified joint refinement for which the limiting statistical error is nonzero. It also distinguishes this deterministic bias from finite-record sampling uncertainty~\cite{omum}.

Convergence results for numerical long-time dynamics include
the work of Hill and S\"uli~\cite{hs}, who established upper
semicontinuity of numerical global attractors for a fully discrete
approximation of the two-dimensional Navier--Stokes equations.
More general frameworks for attractor approximation and convergence
of stationary statistical properties are developed
in~\cite{hlr,wang2010,wang}. These results require approximation
and compactness hypotheses beyond the properties listed above.
 In particular, a bounded family in an infinite-dimensional phase space need not be precompact. Here order-one energy survives in modes whose wavenumbers tend to infinity. We give a short interpretation in terms of attractors and invariant measures after constructing the invariant circle. The statistical counterexample itself is formulated directly in terms of an ordinary time average and does not require those notions.

The rest of the note is organized as follows. Section~\ref{sec:experiment} specifies the analytic datum and presents the joint refinement experiment and its limiting statistics. Section~\ref{sec:scheme} defines the splitting and verifies its finite-time convergence and absorbing estimate. Section~\ref{sec:circle} gives the two-mode calculation. The proposition on the growing observation window is proved in Section~\ref{sec:onset}. Section~\ref{sec:mhd} embeds the construction in the full two-dimensional MHD system. Concluding remarks are given in Section~\ref{sec:conclusion}. The appendices contain the full-space MHD convergence proof and the fixed-grid asymptotic analysis.

\section{The scalar example and the refinement experiment}\label{sec:experiment}
On the mean-zero real space $X=\dot L^2(\T)$, $\T=\mathbb R/(2\pi\mathbb Z)$, take
\begin{equation}
 v_t-Cv_y=v_{yy}+\sqrt2 F\cos y,\qquad C=\tfrac12,\quad F=\tfrac14 .
 \label{eq:pde}
\end{equation}
Use normalized Lebesgue measure and write $v=\sqrt2\,\re\sum_{j\ge1}a_j\ee^{\ii jy}$. Thus $\norm{v}_2^2=\sum|a_j|^2$, and $A(v)=\re a_1$ is the coefficient of the unit vector $\sqrt2\cos y$. The Fourier equations are $\dot a_j=(-j^2+\ii Cj)a_j+F\mathbf1_{j=1}$ and have the unique equilibrium
\[
 V(y)=\sqrt2\,\re(a_*\ee^{\ii y}),\qquad a_*=F/(1-\ii C)=(2+\ii)/10 .
\]
Indeed, $a_1(t)-a_*=(a_1(0)-a_*)\ee^{(-1+\ii C)t}$, and $a_j(t)=a_j(0)\ee^{(-j^2+\ii Cj)t}$ for $j\ge2$. Thus every solution satisfies $\norm{v(t)-V}_2\le\ee^{-t}\norm{v(0)-V}_2$. Choose one analytic field with coefficients
\begin{equation}
 a_1^0=a_*,\qquad a_j^0=10^{-3}\ee^{-j/64}\quad(j\ge2).
 \label{eq:data}
\end{equation}
The exponential decay of these coefficients gives an analytic extension to $|\operatorname{Im} y|<1/64$. On grid $N$ use its orthogonal projection onto modes $1,\ldots,N$. The PDE gives $A(v(t))=1/5$ throughout the experiment, including the transient in the other modes.

Let $a^n$ denote the numerical coefficients for the splitting defined in Section~\ref{sec:scheme}. Put $A_N(t)=\re a_1^n$ for $n\tau\le t<(n+1)\tau$, and define the full-run and late-window averages by
\begin{equation}
 \avg_N(T)=\frac1T\int_0^T A_N(t)\,dt,\qquad
 \avg_N^{\rm late}(T)=\frac2T\int_{T/2}^T A_N(t)\,dt.
 \label{eq:averages}
\end{equation}
We use $2N+1$ grid points, the step $\tau=4N^{-4/3}$, and the final time $T_N=N$. The number of positive Fourier modes and the final time therefore double together. This is one concrete growing-window refinement, not a proposed universal relation between dimension and equilibration time.

Table~\ref{tab:refine} records the two averages. Both converge under refinement, but neither converges to the PDE value. The finite-grid entries are computed from the modal recurrence; the last row follows from Proposition~\ref{prop:joint}. Integration uses the piecewise constant convention in \eqref{eq:averages}, including fractional steps at window endpoints. Reproduction code and the earlier fixed-$T=140$ snapshot experiment are supplied with the source.

\begin{table}[ht]
\centering
\caption{Simultaneous refinement and observation-time doubling, $T_N=N$. The exact PDE value is $0.200000$ in both average columns on every grid. Relative deficits are measured against that value.}
\label{tab:refine}
\begin{tabular}{r r r r r}\toprule
&\multicolumn{2}{c}{Full run $[0,N]$}&\multicolumn{2}{c}{Late window $[N/2,N]$}\\
\cmidrule(lr){2-3}\cmidrule(lr){4-5}
$N$ & $\avg_N(N)$ & Deficit & $\avg_N^{\rm late}(N)$ & Deficit\\\midrule
32 & 0.193326 & 3.34\% & 0.186751 & 6.62\%\\
64 & 0.183793 & 8.10\% & 0.173303 & 13.35\%\\
128 & 0.178930 & 10.54\% & 0.172698 & 13.65\%\\
256 & 0.176512 & 11.74\% & 0.172527 & 13.74\%\\
512 & 0.175315 & 12.34\% & 0.172459 & 13.77\%\\
1024 & 0.174722 & 12.64\% & 0.172432 & 13.78\%\\
\midrule
$N\to\infty$ & $0.174138$ & $12.93\%$ & $0.172414$ & $13.79\%$\\\bottomrule
\end{tabular}
\end{table}

The distinction between the two columns is the fraction of the record occupied by the transient. The limiting full-run mean includes that transient. The late-window mean converges to the incorrect plateau itself. The following proposition identifies both limits for the particular analytic datum \eqref{eq:data}.

\begin{proposition}[Joint refinement from one analytic datum]\label{prop:joint}
For the projected data \eqref{eq:data}, if $0<\alpha<1/16<\beta$, then
\begin{equation}
 \sup_{0\le t\le\alpha N}|A_N(t)-1/5|\to0,\qquad
 \sup_{t\ge\beta N}|A_N(t)-5/29|\to0. \label{eq:plateaux}
\end{equation}
In particular
\begin{equation}
 \lim_{N\to\infty}\avg_N(N)=\tfrac1{16}\,\tfrac15+
 \tfrac{15}{16}\,\tfrac5{29}=\tfrac{101}{580},\qquad
 \lim_{N\to\infty}\frac{1/5-\avg_N(N)}{1/5}=\tfrac{15}{116}.\label{eq:mean}
\end{equation}
The late-window mean $\avg_N^{\rm late}(N)$ converges to $5/29$, a relative deficit of $4/29$.
\end{proposition}

\begin{figure}[ht]
\centering
\begin{tikzpicture}[x=1cm,y=1cm,font=\small]
\draw[->] (0,0)--(10.85,0) node[right] {$t/N$};
\draw[->] (0,0)--(0,3.55) node[above] {$A_N$};
\draw (0.000,0)--++(0,-.07) node[below] {0};
\draw (1.750,0)--++(0,-.07) node[below] {0.05};
\draw (3.500,0)--++(0,-.07) node[below] {0.1};
\draw (5.250,0)--++(0,-.07) node[below] {0.15};
\draw (7.000,0)--++(0,-.07) node[below] {0.2};
\draw (8.750,0)--++(0,-.07) node[below] {0.25};
\draw (10.500,0)--++(0,-.07) node[below] {0.3};
\draw[gray!28] (0,0.100)--(10.5,0.100);
\draw (0,0.100)--++(-.07,0) node[left] {0.17};
\draw[gray!28] (0,1.100)--(10.5,1.100);
\draw (0,1.100)--++(-.07,0) node[left] {0.18};
\draw[gray!28] (0,2.100)--(10.5,2.100);
\draw (0,2.100)--++(-.07,0) node[left] {0.19};
\draw[gray!28] (0,3.100)--(10.5,3.100);
\draw (0,3.100)--++(-.07,0) node[left] {0.20};
\draw[slate,line width=1pt] plot coordinates {(0.0000,3.1000) (0.0700,3.1000) (0.1400,3.1000) (0.2100,3.1000) (0.2800,3.1000) (0.3500,3.1000) (0.4200,3.1000) (0.4900,3.1000) (0.5600,3.1000) (0.6300,3.1000) (0.7000,3.1000) (0.7700,3.1000) (0.8400,3.1000) (0.9100,3.1000) (0.9800,3.1000) (1.0500,3.1000) (1.1200,3.1000) (1.1900,3.1000) (1.2600,3.1000) (1.3300,3.1000) (1.4000,3.1000) (1.4700,3.1000) (1.5400,3.1000) (1.6100,3.1000) (1.6800,3.1000) (1.7500,3.1000) (1.8200,3.1000) (1.8900,3.0999) (1.9600,3.0999) (2.0300,3.0999) (2.1000,3.0999) (2.1700,3.0999) (2.2400,3.0999) (2.3100,3.0999) (2.3800,3.0999) (2.4500,3.0998) (2.5200,3.0998) (2.5900,3.0998) (2.6600,3.0998) (2.7300,3.0997) (2.8000,3.0997) (2.8700,3.0997) (2.9400,3.0996) (3.0100,3.0996) (3.0800,3.0995) (3.1500,3.0994) (3.2200,3.0994) (3.2900,3.0993) (3.3600,3.0992) (3.4300,3.0991) (3.5000,3.0989) (3.5700,3.0988) (3.6400,3.0986) (3.7100,3.0985) (3.7800,3.0982) (3.8500,3.0980) (3.9200,3.0977) (3.9900,3.0974) (4.0600,3.0971) (4.1300,3.0967) (4.2000,3.0962) (4.2700,3.0957) (4.3400,3.0952) (4.4100,3.0945) (4.4800,3.0938) (4.5500,3.0929) (4.6200,3.0920) (4.6900,3.0909) (4.7600,3.0896) (4.8300,3.0882) (4.9000,3.0866) (4.9700,3.0848) (5.0400,3.0828) (5.1100,3.0805) (5.1800,3.0779) (5.2500,3.0749) (5.3200,3.0715) (5.3900,3.0677) (5.4600,3.0634) (5.5300,3.0586) (5.6000,3.0530) (5.6700,3.0468) (5.7400,3.0398) (5.8100,3.0319) (5.8800,3.0229) (5.9500,3.0129) (6.0200,3.0016) (6.0900,2.9889) (6.1600,2.9746) (6.2300,2.9586) (6.3000,2.9408) (6.3700,2.9208) (6.4400,2.8986) (6.5100,2.8740) (6.5800,2.8467) (6.6500,2.8165) (6.7200,2.7832) (6.7900,2.7468) (6.8600,2.7069) (6.9300,2.6635) (7.0000,2.6165) (7.0700,2.5658) (7.1400,2.5115) (7.2100,2.4535) (7.2800,2.3920) (7.3500,2.3272) (7.4200,2.2594) (7.4900,2.1888) (7.5600,2.1159) (7.6300,2.0412) (7.7000,1.9650) (7.7700,1.8880) (7.8400,1.8107) (7.9100,1.7336) (7.9800,1.6573) (8.0500,1.5822) (8.1200,1.5087) (8.1900,1.4374) (8.2600,1.3685) (8.3300,1.3022) (8.4000,1.2389) (8.4700,1.1786) (8.5400,1.1215) (8.6100,1.0676) (8.6800,1.0169) (8.7500,0.9693) (8.8200,0.9247) (8.8900,0.8832) (8.9600,0.8445) (9.0300,0.8085) (9.1000,0.7751) (9.1700,0.7441) (9.2400,0.7154) (9.3100,0.6888) (9.3800,0.6643) (9.4500,0.6416) (9.5200,0.6206) (9.5900,0.6012) (9.6600,0.5833) (9.7300,0.5668) (9.8000,0.5516) (9.8700,0.5375) (9.9400,0.5245) (10.0100,0.5125) (10.0800,0.5015) (10.1500,0.4913) (10.2200,0.4819) (10.2900,0.4732) (10.3600,0.4652) (10.4300,0.4578) (10.5000,0.4510)};
\draw[teal,line width=1pt] plot coordinates {(0.0000,3.1000) (0.0700,3.1000) (0.1400,3.1000) (0.2100,3.1000) (0.2800,3.1000) (0.3500,3.1000) (0.4200,3.1000) (0.4900,3.1000) (0.5600,3.1000) (0.6300,3.1000) (0.7000,3.1000) (0.7700,3.1000) (0.8400,3.1000) (0.9100,3.1000) (0.9800,3.1000) (1.0500,3.1000) (1.1200,3.1000) (1.1900,3.1000) (1.2600,3.1000) (1.3300,3.1000) (1.4000,3.1000) (1.4700,3.1000) (1.5400,3.1000) (1.6100,3.1000) (1.6800,3.1000) (1.7500,3.1000) (1.8200,3.1000) (1.8900,3.1000) (1.9600,3.1000) (2.0300,3.0999) (2.1000,3.0999) (2.1700,3.0999) (2.2400,3.0999) (2.3100,3.0998) (2.3800,3.0998) (2.4500,3.0997) (2.5200,3.0997) (2.5900,3.0996) (2.6600,3.0995) (2.7300,3.0993) (2.8000,3.0991) (2.8700,3.0988) (2.9400,3.0985) (3.0100,3.0980) (3.0800,3.0975) (3.1500,3.0967) (3.2200,3.0958) (3.2900,3.0945) (3.3600,3.0930) (3.4300,3.0909) (3.5000,3.0883) (3.5700,3.0849) (3.6400,3.0806) (3.7100,3.0750) (3.7800,3.0678) (3.8500,3.0586) (3.9200,3.0468) (3.9900,3.0318) (4.0600,3.0127) (4.1300,2.9886) (4.2000,2.9581) (4.2700,2.9201) (4.3400,2.8728) (4.4100,2.8148) (4.4800,2.7444) (4.5500,2.6602) (4.6200,2.5614) (4.6900,2.4478) (4.7600,2.3201) (4.8300,2.1801) (4.9000,2.0308) (4.9700,1.8761) (5.0400,1.7202) (5.1100,1.5674) (5.1800,1.4215) (5.2500,1.2855) (5.3200,1.1612) (5.3900,1.0497) (5.4600,0.9511) (5.5300,0.8649) (5.6000,0.7901) (5.6700,0.7257) (5.7400,0.6704) (5.8100,0.6232) (5.8800,0.5830) (5.9500,0.5486) (6.0200,0.5194) (6.0900,0.4946) (6.1600,0.4734) (6.2300,0.4554) (6.3000,0.4401) (6.3700,0.4271) (6.4400,0.4160) (6.5100,0.4066) (6.5800,0.3985) (6.6500,0.3917) (6.7200,0.3859) (6.7900,0.3809) (6.8600,0.3767) (6.9300,0.3732) (7.0000,0.3701) (7.0700,0.3675) (7.1400,0.3653) (7.2100,0.3634) (7.2800,0.3618) (7.3500,0.3605) (7.4200,0.3593) (7.4900,0.3583) (7.5600,0.3575) (7.6300,0.3568) (7.7000,0.3562) (7.7700,0.3557) (7.8400,0.3552) (7.9100,0.3549) (7.9800,0.3545) (8.0500,0.3543) (8.1200,0.3540) (8.1900,0.3538) (8.2600,0.3537) (8.3300,0.3535) (8.4000,0.3534) (8.4700,0.3533) (8.5400,0.3532) (8.6100,0.3531) (8.6800,0.3531) (8.7500,0.3530) (8.8200,0.3530) (8.8900,0.3529) (8.9600,0.3529) (9.0300,0.3529) (9.1000,0.3529) (9.1700,0.3528) (9.2400,0.3528) (9.3100,0.3528) (9.3800,0.3528) (9.4500,0.3528) (9.5200,0.3528) (9.5900,0.3528) (9.6600,0.3528) (9.7300,0.3528) (9.8000,0.3528) (9.8700,0.3527) (9.9400,0.3527) (10.0100,0.3527) (10.0800,0.3527) (10.1500,0.3527) (10.2200,0.3527) (10.2900,0.3527) (10.3600,0.3527) (10.4300,0.3527) (10.5000,0.3527)};
\draw[wine,line width=1pt] plot coordinates {(0.0000,3.1000) (0.0700,3.1000) (0.1400,3.1000) (0.2100,3.1000) (0.2800,3.1000) (0.3500,3.1000) (0.4200,3.1000) (0.4900,3.1000) (0.5600,3.1000) (0.6300,3.1000) (0.7000,3.1000) (0.7700,3.1000) (0.8400,3.1000) (0.9100,3.1000) (0.9800,3.1000) (1.0500,3.1000) (1.1200,3.1000) (1.1900,3.1000) (1.2600,3.1000) (1.3300,3.1000) (1.4000,3.1000) (1.4700,3.1000) (1.5400,3.1000) (1.6100,3.1000) (1.6800,3.1000) (1.7500,3.1000) (1.8200,3.1000) (1.8900,3.1000) (1.9600,3.1000) (2.0300,3.1000) (2.1000,3.1000) (2.1700,3.0999) (2.2400,3.0998) (2.3100,3.0994) (2.3800,3.0984) (2.4500,3.0954) (2.5200,3.0873) (2.5900,3.0650) (2.6600,3.0051) (2.7300,2.8538) (2.8000,2.5221) (2.8700,1.9730) (2.9400,1.3654) (3.0100,0.9105) (3.0800,0.6434) (3.1500,0.5005) (3.2200,0.4256) (3.2900,0.3863) (3.3600,0.3658) (3.4300,0.3550) (3.5000,0.3494) (3.5700,0.3464) (3.6400,0.3449) (3.7100,0.3441) (3.7800,0.3436) (3.8500,0.3434) (3.9200,0.3433) (3.9900,0.3432) (4.0600,0.3432) (4.1300,0.3432) (4.2000,0.3432) (4.2700,0.3432) (4.3400,0.3432) (4.4100,0.3432) (4.4800,0.3432) (4.5500,0.3432) (4.6200,0.3432) (4.6900,0.3432) (4.7600,0.3432) (4.8300,0.3432) (4.9000,0.3432) (4.9700,0.3432) (5.0400,0.3432) (5.1100,0.3432) (5.1800,0.3432) (5.2500,0.3432) (5.3200,0.3432) (5.3900,0.3432) (5.4600,0.3432) (5.5300,0.3432) (5.6000,0.3432) (5.6700,0.3432) (5.7400,0.3432) (5.8100,0.3432) (5.8800,0.3432) (5.9500,0.3432) (6.0200,0.3432) (6.0900,0.3432) (6.1600,0.3432) (6.2300,0.3432) (6.3000,0.3432) (6.3700,0.3432) (6.4400,0.3432) (6.5100,0.3432) (6.5800,0.3432) (6.6500,0.3432) (6.7200,0.3432) (6.7900,0.3432) (6.8600,0.3432) (6.9300,0.3432) (7.0000,0.3432) (7.0700,0.3432) (7.1400,0.3432) (7.2100,0.3432) (7.2800,0.3432) (7.3500,0.3432) (7.4200,0.3432) (7.4900,0.3432) (7.5600,0.3432) (7.6300,0.3432) (7.7000,0.3432) (7.7700,0.3432) (7.8400,0.3432) (7.9100,0.3432) (7.9800,0.3432) (8.0500,0.3432) (8.1200,0.3432) (8.1900,0.3432) (8.2600,0.3432) (8.3300,0.3432) (8.4000,0.3432) (8.4700,0.3432) (8.5400,0.3432) (8.6100,0.3432) (8.6800,0.3432) (8.7500,0.3432) (8.8200,0.3432) (8.8900,0.3432) (8.9600,0.3432) (9.0300,0.3432) (9.1000,0.3432) (9.1700,0.3432) (9.2400,0.3432) (9.3100,0.3432) (9.3800,0.3432) (9.4500,0.3432) (9.5200,0.3432) (9.5900,0.3432) (9.6600,0.3432) (9.7300,0.3432) (9.8000,0.3432) (9.8700,0.3432) (9.9400,0.3432) (10.0100,0.3432) (10.0800,0.3432) (10.1500,0.3432) (10.2200,0.3432) (10.2900,0.3432) (10.3600,0.3432) (10.4300,0.3432) (10.5000,0.3432)};
\draw[black,densely dashed,line width=.6pt] (0,3.1000)--(2.1875,3.1000);
\draw[black,densely dashed,line width=.6pt] (2.1875,0.3414)--(10.5,0.3414);
\draw[black!60,densely dotted] (2.1875,0)--(2.1875,3.20);
\node[anchor=south] at (2.1875,3.20) {$1/16$};
\draw[slate,line width=1pt] (0.400,-.85)--++(.55,0);
\node[anchor=west] at (0.970,-.85) {$N=128$};
\draw[teal,line width=1pt] (2.950,-.85)--++(.55,0);
\node[anchor=west] at (3.520,-.85) {$N=256$};
\draw[wine,line width=1pt] (5.500,-.85)--++(.55,0);
\node[anchor=west] at (6.070,-.85) {$N=1024$};
\draw[black,densely dashed,line width=1pt] (8.050,-.85)--++(.55,0);
\node[anchor=west] at (8.620,-.85) {limit};
\end{tikzpicture}
\caption{The first cosine coefficient against rescaled time. Each curve starts from the projection of the same analytic field. The limiting profile changes from $1/5$ to $5/29$ at $t/N=1/16$. The PDE observable stays at $1/5$ across the plot. Curves use linear interpolation between numerical time levels.}\label{fig:layers}
\end{figure}
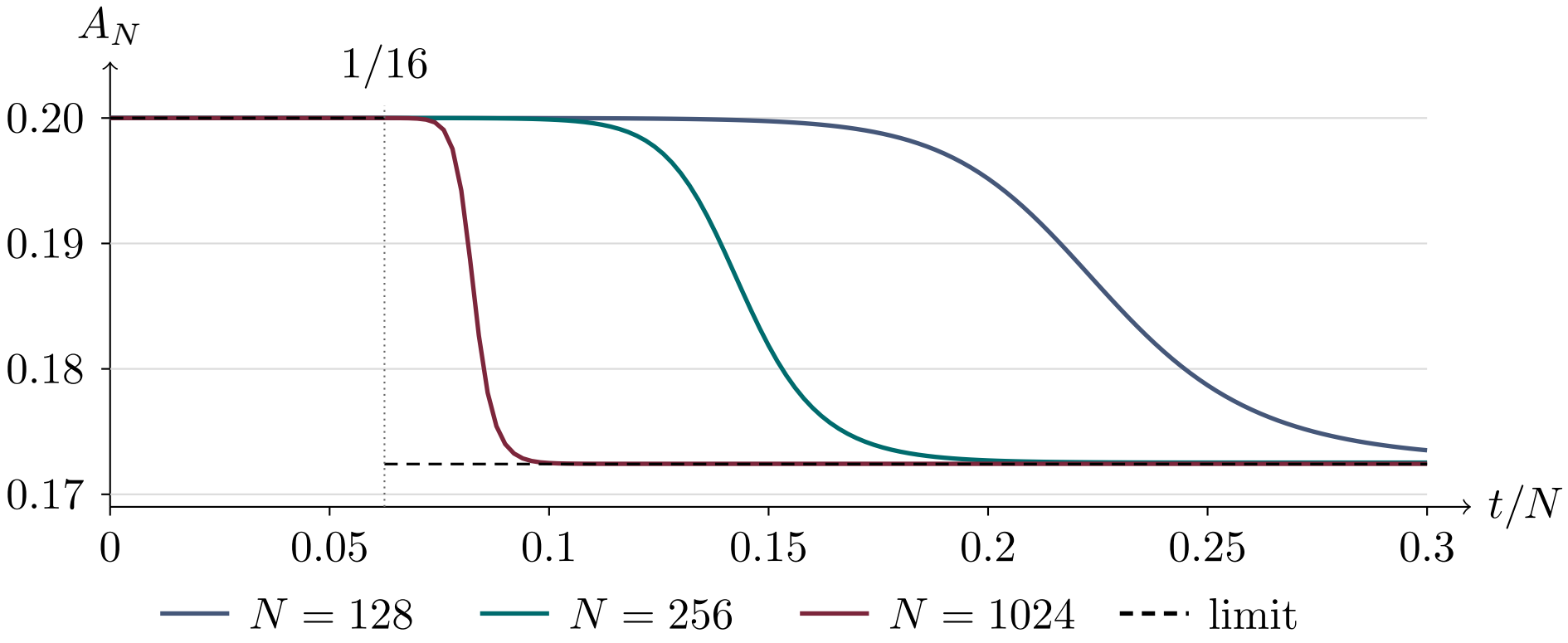

Figure~\ref{fig:layers} locates the onset of the error within each run. The first harmonic is resolved even on the coarsest grid. The choice of an exponentially small, nonzero cutoff seed makes the onset time calculable and keeps the initial field identical across refinements. The statistic needs neither a grid-dependent observable nor a special initial point on a discrete invariant set.

\section{The splitting and its finite-time properties}\label{sec:scheme}
Let $M=2N+1$, $\delta=2\pi/M$, and $t_n=n\tau$. In the following formulas $N\ge2$. Take an explicit midpoint step for $C\partial_y$ using the spectral derivative, and normalize the resulting field to its incoming $L^2$ norm. Next apply the semigroup generated by the square of the centered first difference $D_0v(y)=[v(y+\delta)-v(y-\delta)]/(2\delta)$. Finally add a fixed forcing increment in the first harmonic. Write $S_N$ for the resulting map on the first $N$ modes. The three operations are
\begin{align}
 R_j&=1+\ii Cj\tau-(Cj\tau)^2/2, \quad r_j=|R_j|,
 &\lambda(a)&=\frac{\norm{a}_2}{\norm{(r_ja_j)_j}_2},\nonumber\\
 \kappa_j&=\frac{\sin(j\delta)}{\delta},\quad d_j=\exp(-\tau\kappa_j^2),
 &p&=d_1R_1,\quad q=(1-p/r_1)a_*,\label{eq:scheme}\\
 a_j^{n+1}&=\lambda(a^n)d_jR_j a_j^n+q\,\mathbf1_{j=1}.\nonumber
\end{align}
At zero the normalized transport is defined to be zero. The quantities $p=p_{N,\tau}$ and $q=q_{N,\tau}$ depend on both discretization parameters. The increment $q$ exactly balances the homogeneous step at $V$, and $q/\tau\to F$. The odd grid removes the exact checkerboard null mode. It leaves a weakly damped mode at its cutoff, since $\kappa_N=\sin(\delta/2)/\delta\to1/2$. The operator is consistent on every fixed Fourier mode, but its damping is not comparable to $j^2$ uniformly over the retained spectrum. This fact alone does not cause the statistical error; the transport and normalization must also be taken into account.

\begin{proposition}[Finite-time convergence, absorption, and equilibrium preservation]\label{prop:good}
For the parameters and refinement law specified above, the scalar map has $V$ as its only fixed point. It has an $L^2$ absorbing ball with radius independent of $N$ and of the initial data. On every fixed time interval it converges in $L^2$, uniformly for initial data in each compact subset of $X$.
\end{proposition}
An absorbing ball means that every bounded set of initial data enters the same ball after a transient; the entrance time may depend on the size of that set. The radius asserted here is uniform over the grids as well.
\begin{proof}
{\it Part I: Equilibrium preservation and uniqueness.} For an unforced mode $j\ge2$, a fixed nonzero coefficient would require $\lambda d_j R_j=1$, impossible since $\Im R_j=Cj\tau>0$. On the first mode the map is $x\mapsto(p/r_1)x+q$, with contraction factor $d_1<1$ and fixed point $a_*$. 

{\it Part II: A uniform $L^2$ absorbing ball.} Transport preserves the norm and $d_N=\max_j d_j$, hence
\[
 \norm{a^n}_2\le d_N^n\norm{a^0}_2+
          |q|\frac{1-d_N^n}{1-d_N}.
\]
Here $(1-d_N)/\tau\to1/4$, so any radius larger than $\sup_{N\ge2}|q|/(1-d_N)$ suffices. Also $d_N^n\le\exp(-c n\tau)$ with $c=\inf_N\kappa_N^2>0$.

{\it Part III: Finite-time convergence.}
For $\tau=4N^{-4/3}$ the exact identity $r_j^2=1+\tau(j/N)^4$ holds, and the advective CFL number $C\tau/\delta$ tends to zero. Write $D=\operatorname{diag}(r_j)$ and remove the unitary phases of $R_j$. The normalized map $a\mapsto\lambda(a)Da$ is $(1+c\tau)$-Lipschitz. Indeed $\lambda(a)=[1+\langle(D^2-I)\hat a,\hat a\rangle]^{-1/2}$ for $\hat a=a/\norm a_2$. Since $\norm{D^2-I}\le\tau$ and $\norm{\hat a-\hat b}\le2\norm{a-b}/\norm b$, one has $|\lambda(a)-\lambda(b)|\norm b\le c\tau\norm{a-b}$. Zero inputs follow by continuity. Diffusion contracts and forcing translates. Every fixed trigonometric subspace containing the first mode is invariant. On that subspace Taylor expansion gives a one-step defect $O(\tau^2+\tau\delta^2)$ on bounded sets. Iteration gives uniform convergence there on $[0,T]$. Uniform approximation by finite Fourier sums on compact sets, the numerical Lipschitz estimate and the PDE contraction give the assertion on $X$.
\end{proof}

For clarity, the finite-time assertion means that for every compact $K\subset X$ and every $T<\infty$,
\[
 \sup_{v_0\in K}\max_{n\tau\le T}
 \|S_N^nP_Nv_0-S(n\tau)v_0\|_2\longrightarrow0,
\]
where $P_N$ is the Fourier projection and $S(t)$ is the PDE solution operator. It does not assert convergence uniformly over all data in a bounded $L^2$ ball. The distinction will be visible in the invariant circles constructed below.

\begin{remark}[Equilibrium preservation for arbitrary scalar parameters]\label{rem:scalarparameters}
The equilibrium property is not restricted to the parameters of the counterexample. Consider, on the same mean-zero periodic phase space,
\[
 v_t-Cv_y=\nu v_{yy}+\sqrt2F\cos y,
 \qquad \nu>0,\quad C,F\in\mathbb R.
\]
Define the corresponding scheme by \eqref{eq:scheme}, with the same definitions of $R_j,r_j,\kappa_j,\lambda$ and with
\[
 a_* =\frac{F}{\nu-\ii C},\qquad
 d_j=\ee^{-\nu\tau\kappa_j^2},\qquad
 q=\left(1-\frac{d_1R_1}{r_1}\right)a_*.
\]
For every $\tau>0$ and every odd grid $M=2N+1$ with $N\ge2$, its fixed-point set is exactly the PDE equilibrium set:
\[
 \operatorname{Fix}(S_{N,\tau}^{\nu,C,F})=\{V_{\nu,C,F}\},
 \qquad V_{\nu,C,F}(y)=\sqrt2\,\re(a_*\ee^{\ii y}).
\]
Indeed, at a nonzero equilibrium $\lambda=1/r_1$, so the first-mode update is $(d_1R_1/r_1)a_*+q=a_*$. For $F=0$, zero is preserved by convention. If $C\ne0$, the nonzero imaginary part of $R_j$ excludes every unforced coefficient from a numerical fixed point. The remaining first-mode map has contraction factor $d_1<1$ and unique fixed point $a_*$. If $C=0$, then $R_j=r_j=1$ and $\lambda=1$; all unforced modes contract by $d_j<1$, and the first-mode map is $x\mapsto d_1x+(1-d_1)F/\nu$. No smallness assumption or time-step restriction is needed for this equilibrium statement.

We call this an \emph{equilibrium-preserving splitting scheme}. The forcing increment cancels the equilibrium defect of the composed normalized-transport and diffusion step. This is not the balanced-splitting construction of Speth--Green--MacNamara--Strang~\cite{sgms}, which redistributes equal and opposite corrections between split vector fields, $A+c_n$ and $B-c_n$. Here the individual substeps generally move the equilibrium; their composition fixes it. The statement above concerns the scalar single-harmonic forcing family and does not assert preservation of arbitrary nonlinear MHD equilibria. The statistical counterexample below retains $\nu=1$, $C=1/2$, $F=1/4$, and the stated refinement law.
\end{remark}

\section{The mechanism: a two-mode invariant circle}\label{sec:circle}
The invariant subspace supported on modes $1$ and $N$ gives a simple exact calculation of the erroneous first-harmonic response. This is a special case used to explain the mechanism. The analytic datum \eqref{eq:data} contains all modes, and its growing-window limit is proved separately in Section~\ref{sec:onset}.

\subsection{The modal gain and the normalization}
Set $m_N=d_Nr_N$. For our parameters,
\begin{equation}
 r_j^2=1+\tau(j/N)^4,\qquad
 g_N:=\frac{\log m_N}{\tau}
 =\frac{\log(1+\tau)}{2\tau}
   -\left(\frac{\sin(\delta/2)}{\delta}\right)^2
 =\frac14+O(\tau+N^{-2}).\label{eq:gain}
\end{equation}
The midpoint amplitude gain at the cutoff has limiting rate $1/2$, whereas its diffusion damping rate tends to $1/4$. This is compatible with a vanishing Courant number: $CN\tau\to0$, but the accumulated amplitude gain has rate $\tau^{-1}\log r_N\sim C^4N^4\tau^3/8=1/2$. At the equilibrium $V$, the normalization is $1/r_1$, and $\tau^{-1}\log r_1\to0$. Thus a small cutoff perturbation initially grows at a positive limiting rate. As its energy becomes appreciable, the common normalization changes the first mode as well.

Write $x=a_1$ and $a_N=h\ee^{\ii\theta}$, with $h>0$. On this subspace the exact recurrence is
\begin{equation}
 \begin{split}
 x^+&=\lambda px+q,\qquad h^+=\lambda m_Nh,\qquad
 \theta^+=\theta+\omega_N\pmod{2\pi},\\
 \lambda^2&=\frac{|x|^2+h^2}{r_1^2|x|^2+r_N^2h^2},\qquad
 \omega_N=\arg R_N .
 \end{split}\label{eq:twomode}
\end{equation}
The phase is independent of the amplitudes. The coupling of the two amplitudes occurs entirely through $\lambda$.

\subsection{The circle and its first-harmonic coefficient}
We seek a fixed first-mode coefficient $b_N$ and a fixed positive cutoff amplitude $\rho_N$. The equation $h^+=h=\rho_N>0$ forces $\lambda=1/m_N$. The first-mode equation and the normalization then give, respectively,
\[
 (1-p/m_N)b_N=q,\qquad
 m_N^2(|b_N|^2+\rho_N^2)=r_1^2|b_N|^2+r_N^2\rho_N^2.
\]
Solving these two equations yields
\begin{equation}
 b_N=\frac{q}{1-p/m_N},\qquad
 \rho_N=|b_N|\sqrt{\frac{m_N^2-r_1^2}{r_N^2-m_N^2}}.
 \label{eq:circle}
\end{equation}
For all sufficiently large $N$, the radius is positive: $r_1<m_N$ follows from \eqref{eq:gain} and $\tau^{-1}\log r_1\to0$, while $m_N<r_N$ follows from $d_N<1$. Also $|p/m_N|=d_1r_1/m_N<1$, so $b_N$ is well-defined. Every point of
\[
 \Gamma_N=\{(a_1,a_N)=(b_N,\rho_N\ee^{\ii\theta}):\theta\in[0,2\pi)\}
\]
has normalization $1/m_N$. One numerical step therefore gives
\[
 a_1^+=b_N,\qquad
 a_N^+=\frac{d_NR_N}{m_N}a_N=\frac{R_N}{r_N}a_N
       =\ee^{\ii\omega_N}a_N.
\]
Thus $S_N\Gamma_N=\Gamma_N$: the circle is invariant and its dynamics is a rigid rotation. This calculation establishes invariance, not attraction. The attraction of the amplitudes on each fixed sufficiently fine grid is proved in Appendix~\ref{sec:grid}.

To determine the refinement limit, expand
\[
 p=1+(-1+\ii C)\tau+o(\tau),\qquad
 m_N=1+\tau/4+o(\tau),\qquad q=F\tau+o(\tau).
\]
Consequently
\begin{equation}
 b_N\longrightarrow b:=\frac{F}{5/4-\ii C}=\frac{5+2\ii}{29},
 \qquad \rho_N\longrightarrow |b|=\frac1{\sqrt{29}}.
 \label{eq:circlelimit}
\end{equation}
For the radius, we used $m_N^2-r_1^2=\tau/2+o(\tau)$ and $r_N^2-m_N^2=\tau/2+o(\tau)$. On this circle the first cosine coefficient is constant, so its time average is $\re b_N$ for every rotation angle. Its limiting relative deficit is
\begin{equation}
 \frac{1/5-5/29}{1/5}=\frac4{29}.
 \label{eq:circlebias}
\end{equation}
The additional damping of the first harmonic is measured by
$-\tau^{-1}\log\lambda=\tau^{-1}\log m_N\to1/4$. It changes the forced response from $F/(1-\ii C)$ to $F/(5/4-\ii C)$.

The mechanism occupies an interval of time-step prefactors. If $\tau=K N^{-4/3}$ and $C$ is fixed, the limiting cutoff gain rate is
$\sigma=C^4K^3/8-1/4$. For $\sigma>0$, the same calculation gives an invariant circle on sufficiently fine grids and $b_N\to F/(1+\sigma-\ii C)$. The particular analytic datum and observation-window calculation in Proposition~\ref{prop:joint} use $K=4$ and $C=1/2$.

\begin{remark}[The interaction of the substeps]\label{rem:interaction}
The diffusion operator alone does not explain the bias. To see this, keep $d_j$ unchanged and replace $R_j$ by the exact transport multiplier $\ee^{\ii Cj\tau}$. The normalization is then identically one. With the corresponding equilibrium-preserving forcing increment $q_{\rm ex}=(1-d_1\ee^{\ii C\tau})a_*$, the first mode obeys
\[
 a_1^{n+1}-a_*=d_1\ee^{\ii C\tau}(a_1^n-a_*).
\]
For \eqref{eq:data}, it remains exactly equal to $a_*$ at every step, independently of the other modes. The unforced modes decay by $d_j$ on each fixed grid. Thus the error in \eqref{eq:circlebias} depends on the combination of transport gain, common normalization, and cutoff damping. 
\end{remark}

\begin{remark}[Attractors and invariant measures]\label{rem:attractors}
A global attractor is a compact invariant set that attracts every bounded set of initial states; see, e.g.,~\cite{temam}. For each fixed $N$, the continuous finite-dimensional map $S_N$ has such a set $\mathcal A_N$ by Proposition~\ref{prop:good}. The PDE attractor is $\{V\}$, whereas
\[
 \{V\}\cup\Gamma_N\subset\mathcal A_N.
\]
The inclusion follows because the equilibrium and the circle consist of bounded complete trajectories. It is not a complete characterization of $\mathcal A_N$. With
$\operatorname{dist}(B,D)=\sup_{b\in B}\inf_{d\in D}\|b-d\|_2$, orthogonality gives
\[
 \operatorname{dist}(\mathcal A_N,\{V\})
 \ge\sqrt{|b_N-a_*|^2+\rho_N^2}
 \longrightarrow\sqrt{\frac{21}{580}}>0.
\]
Hence the numerical attractors do not converge to the PDE attractor in this one-sided distance. In particular, the union of the numerical attractors is not precompact in $L^2$: the amplitudes $\rho_N$ stay away from zero in modes escaping to infinity.

An invariant probability measure is a distribution of states unchanged by one step of the map. Uniform phase measure $\mu_N$ on $\Gamma_N$ is invariant under its rotation, and
\[
 \int A\,d\mu_N=\re b_N\longrightarrow\frac5{29},\qquad
 \int A\,d\delta_V=\frac15.
\]
The PDE has only the invariant probability $\delta_V$. These expectations are incompatible with convergence to that measure (one may replace $A$ by a bounded continuous cutoff equal to $A$ on the common absorbing ball). No irrationality assumption is needed for this measure or its expectation. The finite-time convergence proved here is uniform on compact sets, not on the nonprecompact union of numerical attractors. Thus the example does not contradict the results of~\cite{hlr,wang2010,wang}: $\bigcup_N\mathcal A_N$ is not precompact, and finite-time convergence is not uniform on it. Starting from a point of $\Gamma_N$, the PDE error at any fixed $T>0$ is at least of order $\rho_N$.
\end{remark}

\section{The growing observation window}\label{sec:onset}
We prove Proposition~\ref{prop:joint}. Write $x_n=a_1^n$, $h_n=|a_N^n|$. Growth at rate $1/4$ from a seed of size $10^{-3}\ee^{-N/64}$ predicts an onset near $t=N/16$. Two estimates are needed to turn this balance into a statement about averages. The accumulated change in normalization before onset is bounded independently of $N$, and all sufficiently late states have the same limiting low-mode amplitude.

\subsection{Growth from the projected analytic tail}\label{sec:seed}

All estimates below are uniform for sufficiently large $N$. The norm obeys $\|a^{n+1}\|_2\le d_N\|a^n\|_2+|q|$. As $\kappa_N^2\to1/4$ and $q/\tau\to F$, all coefficients are uniformly bounded. Also $1/r_N\le\lambda_n\le1/r_1$. Subtract the first-mode equilibrium equation $a_*=(p/r_1)a_*+q$ from the update for $x_n$. Since $|p|\lambda_n\le d_1$ and $x_0=a_*$,
\[
 \frac{|x_n-a_*|}{|a_*|}\le
 \frac{|p|}{1-d_1}\left(\frac1{r_1}-\frac1{r_N}\right)
 =\frac12+o(1).
\]
In particular $|x_n|\ge l_0>0$. On $2\le j<N$, the minimum of $\kappa_j$ occurs at one of the endpoints and tends to $3/2$. Since $\log r_j/\tau\le1/2$, there is $c>0$ such that
$|a_j^n|\le |a_j^0|e^{-ct_n}$ throughout this range. Thus $\sum_{j=2}^{N-1}j^4|a_j^n|^2$ is uniformly bounded, and $\sum_{j=2}^{N-1}|a_j^n|^2\le C_0 e^{-2ct_n}$.

The normalization has the exact form
\[
 \lambda_n=(1+\tau P_n)^{-1/2},\qquad
 P_n=\frac{\sum_{j=1}^N (j/N)^4|a_j^n|^2}{\sum_{j=1}^N|a_j^n|^2}.
\]
The preceding estimates give $0\le -\tau^{-1}\log\lambda_n\le C_1(N^{-4}+h_n^2)$.
Hence
\[
 g_N-C_1(N^{-4}+h_n^2)\le
 \tau^{-1}\log(h_{n+1}/h_n)\le g_N. 
\]
For $t_n\le\alpha N$ with $\alpha<1/16$, the upper bound implies $h_n\le10^{-3}\exp(-N/64+g_N\alpha N)$, exponentially small in $N$. On this interval $P_n=O(N^{-4}+h_n^2)$ and $r_1^2=1+\tau N^{-4}$, so $\sup|\lambda_n-1/r_1|\le C\tau\bigl(N^{-4}+\sup_n h_n^2\bigr)=o(\tau)$.
The first-mode recursion, summed with contraction factor $d_1$ and $1-d_1\sim\tau$, proves the first assertion of \eqref{eq:plateaux}.

Choose a fixed small $\eta>0$ so that the lower growth rate in the growth inequality exceeds $1/8$ whenever $h_n\le\eta$. The first entrance index $k$ with $h_k\ge\eta$ has $t_k=O(N)$, by the positive growth bound and the initial seed. Also $\eta\le h_k\le\eta e^{g_N\tau}$. The same growth bound backwards from $h_{k-1}<\eta$ yields $\sum_{n<k}\tau h_n^2\le\eta^2\tau/(1-e^{-\tau/4})=O(1)$. Summing the growth inequality now gives
\[
 t_k=(N/64+O(1))/g_N=N/16+O(1), 
\]
using $N(\tau+N^{-2})=o(1)$. After time $t_k$, $h_n\ge\eta/2$. Indeed, the one-step factor is at least $d_N>1/2$, and once $h_n\le\eta$ it grows. The constant in this entrance-time estimate depends on the chosen threshold and seed prefactor.

\subsection{The limiting amplitudes after onset}
Choose any sequence of grids and observation indices such that $N\to\infty$ and $t_n-t_k\to\infty$. Translate physical time to these observation times. On every bounded translated interval, $|x|,h$ are bounded above and away from zero. The intermediate-mode energy tends uniformly to zero, so
\[
 P_n=f(x_n,h_n)+o(1),\qquad
 f(x,h)=\frac{h^2}{|x|^2+h^2}.
\]
The updates for $x,h$ have uniformly bounded difference quotients. Using
$p=1+(-1+i/2)\tau+o(\tau)$, $q/\tau\to1/4$,
$\lambda_n=1-\tau P_n/2+O(\tau^2)$, and $d_Nr_N=e^{\tau g_N}$, they are consistent, uniformly on the translated interval, with
\[
 \dot x=(-1+i/2-f/2)x+1/4,\qquad
 \dot h=(1/4-f/2)h. 
\]
The piecewise linear interpolants therefore have subsequences converging uniformly on every compact interval. Summing the recurrences and passing to the limit gives the displayed differential equations. A diagonal subsequence yields a complete bounded solution with $h$ and $|x|$ bounded away from zero for all real times.

\textbf{Rigidity of the limiting solution.} Let $b=(1/4)/(5/4-i/2)=(5+2i)/29$. For a complete solution as above put $D=\sup_t|x(t)-b|/|b|$. Subtracting the equation for $b$ at $f=1/2$ and integrating from the distant past gives
\[
 D\le\tfrac12\sup_t|f(x(t),h(t))-1/2|\le 1/4,
\]
since the linear evolution factor has modulus at most $e^{-(t-s)}$.
Write $l=\inf_t |x(t)|$ and $u=\sup_t |x(t)|$. The right-hand side of the $h$ equation increases with $|x|$. With $|x|=X$ held fixed, the positive scalar solution converges monotonically to $X$ from every positive initial value. Comparing from time $-S$ with $X=l,u$ and fixed positive lower and upper bounds for $h(-S)$, and sending $S\to\infty$, yields $l\le h(t)\le u$.
Thus $h/|x|$ lies between $(1-D)/(1+D)$ and its reciprocal. Inserting these endpoints into $z^2/(1+z^2)$ gives
\[
 \sup_t|f-1/2|\le D/(1+D^2)\le D .
\]
Consequently $D\le D/2$ and $x\equiv b$, $h\equiv |b|$.

Every translated limit has this same first harmonic. In particular any sequence with $t_n\ge\beta N-O(\tau)$ and $\beta>1/16$ converges to $b$ by the entrance-time estimate. This proves the uniform late-time claim \eqref{eq:plateaux}. The phase of $a_N$ is immaterial for the statistic.

\subsection{The time averages}
For $T=LN$, substitute $s=t/N$ in the average. Proposition~\ref{prop:good} supplies a common bound, and \eqref{eq:plateaux} gives pointwise convergence at every $s\ne1/16$. Dominated convergence yields the more general law
\[
 \lim_{N\to\infty}\avg_N(LN)=
 \begin{cases}
 1/5,&0<L\le 1/16,\\
 5/29+(1/5-5/29)/(16L),& L>1/16.
 \end{cases}
\]
Taking $L=1$ proves \eqref{eq:mean}. For the late-window mean choose any $\beta$ with $1/16<\beta<1/2$. The second assertion of \eqref{eq:plateaux} applies throughout $[N/2,N]$, and hence $\avg_N^{\rm late}(N)\to5/29$. This completes the proof of Proposition~\ref{prop:joint}.

\section{Embedding in two-dimensional incompressible MHD}\label{sec:mhd}
We next place the scalar construction inside a scheme for the full two-dimensional MHD equations. The invariant subspace gives the explicit counterexample, while the absorbing estimate and finite-time convergence are properties of the full scheme.

\subsection{The model and the aligned-shear subspace}
On $\T^2$ let $\mathbf u,\mathbf b$ be mean-zero solenoidal velocity and magnetic fluctuations. The total magnetic field is $C\ey+\mathbf b$. Set viscosity and resistivity equal to one and introduce the Elsasser variables $\mathbf z^\pm=\mathbf u\pm\mathbf b$. The equations become
\begin{equation}
 \begin{split}
 \partial_t\mathbf z^\pm\mp C\partial_y\mathbf z^\pm+
    (\mathbf z^\mp\cdot\nabla)\mathbf z^\pm+\nabla p
    &=\Delta\mathbf z^\pm+\mathbf f\pm\mathbf g,\\
 \nabla\cdot\mathbf z^\pm&=0,\qquad
 \mathbf f=\mathbf g=F\cos(y)\ex/\sqrt2,
 \end{split}\label{eq:mhd}
\end{equation}
with $C=1/2$ and $F=1/4$. All spatial integrals below use normalized measure. The phase space for the pair is the linear space $H_\sigma\times H_\sigma$, where
\[
 H_\sigma=\{\mathbf v\in L^2(\T^2;\mathbb R^2):
 \nabla\cdot\mathbf v=0,\ \textstyle\int_{\T^2}\mathbf v=0\}.
\]
Specifying the constant magnetic background fixes a conserved mean. Classical two-dimensional well-posedness provides the evolution~\cite{st}.

The linear subspace
\[
 \mathcal S=\{(\mathbf z^+,\mathbf z^-)=(v(y)\ex,0):v\in\dot L^2(\T)\}
\]
is invariant. Indeed the minus equation is unforced, and zero minus field remains zero. The cross-advection then vanishes in the plus equation, the pressure may be taken constant, and the remaining equation is exactly \eqref{eq:pde}. This reduction does not use smallness of the forcing. Smallness enters the estimate below which shows attraction of the shear in the full phase space.

\subsection{The full numerical scheme}
Let $P_N$ denote the joint Leray and square Fourier projection onto zero-mean solenoidal fields with $|k_x|,|k_y|\le N$. All nonlinear products are exact Galerkin products. For a pair $Z=(\mathbf z^+,\mathbf z^-)$ define
\[
 K^\pm(Z)=-P_N[((\mathbf z^\mp\mp C\ey)\cdot\nabla)\mathbf z^\pm].
\]
The first substep is explicit midpoint transport with separate normalization of the two Elsasser fields:
\begin{equation}
 Y=Z+\tfrac\tau2K(Z),\qquad R=Z+\tau K(Y),\qquad
 T^\pm=\frac{\|\mathbf z^\pm\|_2}{\|R^\pm\|_2}R^\pm.
 \label{eq:mhdtransport}
\end{equation}
Zero input in either component is mapped to zero. A nonzero input has nonzero denominator, since skew symmetry gives
\[
 \langle R^\pm,Y^\pm\rangle
 =\langle\mathbf z^\pm,Y^\pm\rangle
 =\|\mathbf z^\pm\|_2^2.
\]
The normalization therefore preserves each incoming component norm.

For the second substep use the diffusion multiplier $d_{k_x}d_{k_y}$, where $d_0=1$, $d_{-j}=d_j$, and $d_j$ is defined in \eqref{eq:scheme}. Denote this operator by $\mathcal D_N$. It is the semigroup at time $\tau$ of $D_{0,x}^2+D_{0,y}^2$ on the odd periodic grid. The third substep adds the forcing increment from \eqref{eq:scheme} only to the plus field:
\begin{equation}
 Z^{n+1}=(\mathcal D_N T^+,\mathcal D_N T^-)
       +(\sqrt2\re(q\ee^{\ii y})\ex,0).
 \label{eq:mhdstep}
\end{equation}
Solenoidality and zero mean are preserved by every substep. Each substep also preserves $\mathcal S$ and restricts there to the scalar scheme \eqref{eq:scheme}.

\begin{proposition}[The full MHD extension]\label{prop:mhd}
Every solution of \eqref{eq:mhd} in $H_\sigma\times H_\sigma$ converges exponentially to $Z_*=(V\ex,0)$. The scheme \eqref{eq:mhdtransport}--\eqref{eq:mhdstep} has $Z_*$ as its only fixed point and admits an $L^2$ absorbing ball for arbitrary initial fields with radius independent of $N$. It converges on fixed time intervals for general smooth two-dimensional trajectories under $\tau=4N^{-4/3}$.

For the projected datum $Z_0=(v_0\ex,0)$ specified by \eqref{eq:data}, the physical velocity observable
\[
 A_u(Z)=\langle\mathbf u\cdot\ex,\sqrt2\cos y\rangle_{L^2(\T^2)}
\]
equals $1/10$ for the PDE at all times. Its numerical mean over $[0,N]$ converges to $101/1160$, and its mean over $[N/2,N]$ converges to $5/58$. The relative deficits are therefore the same as in Proposition~\ref{prop:joint}.
\end{proposition}
\begin{proof}
\emph{Attraction in the full PDE phase space.}
Set $\mathbf w=\mathbf z^+-V\ex$, $\mathbf s=\mathbf z^-$, and
$E=\|\mathbf w\|_2^2+\|\mathbf s\|_2^2$. Testing the perturbation equations by $\mathbf w,\mathbf s$ cancels the skew transport terms and gives
\[
 \tfrac12\frac{dE}{dt}+\|\nabla\mathbf w\|_2^2+\|\nabla\mathbf s\|_2^2
 =-\int_{\T^2}V_y(\mathbf s\cdot\ey)(\mathbf w\cdot\ex)
 \le\tfrac12\|V_y\|_\infty E.
\]
Poincar\'e's inequality yields exponential decay whenever
$\|V_y\|_\infty=\sqrt2|F|/\sqrt{1+C^2}<2$. For our parameters it gives the explicit estimate
\begin{equation}
 E(t)\le E(0)\exp[-(2-1/\sqrt{10})t].\label{eq:mhddecay}
\end{equation}
This proves global attraction and uniqueness of the PDE equilibrium, including for non-aligned initial data. The PDE global attractor is consequently $\{Z_*\}$.

\emph{Absorption and numerical fixed points.}
Transport preserves the component norms. On zero-mean fields, every diffusion multiplier has modulus at most $d_N<1$, because at least one coordinate wavenumber is nonzero. The forcing increment has product norm $|q|$. Thus
\begin{align}
 \|Z^{n+1}\|&\le d_N\|Z^n\|+|q|,&
 \|\mathbf z^{-,n+1}\|_2&\le d_N\|\mathbf z^{-,n}\|_2,\nonumber\\
 \|Z^n\|&\le d_N^n\|Z^0\|+
 |q|\frac{1-d_N^n}{1-d_N}.&&\label{eq:mhdabsorb}
\end{align}
The scalar bound on $|q|/(1-d_N)$ proves absorption uniformly in $N$, with no alignment or smoothness condition on the initial numerical fields.

At a fixed point the minus estimate forces $\mathbf z^-=0$. The remaining transport is linear before normalization, with multiplier $R_{k_y}$. An unforced coefficient with $k_y\ne0$ must vanish because its step multiplier has nonzero imaginary part. A nonconstant coefficient with $k_y=0$ must also vanish: its transport multiplier is one, the normalization is at most one, and diffusion is strictly contractive. Only the forced pair $(k_x,k_y)=(0,\pm1)$ remains. Solenoidality makes this field parallel to $\ex$, and the scalar first-mode calculation gives the sole fixed point $V\ex$.

\emph{Convergence and the statistic.}
The finite-time error estimate for general smooth trajectories is proved in Appendix~\ref{sec:full}; its proof does not use alignment. For the special datum in the proposition, invariance of $\mathcal S$ reduces the scheme exactly to \eqref{eq:scheme}. Since $\mathbf u=\mathbf z^+/2$ on this subspace, both the PDE and numerical observables are one half of their scalar counterparts. Proposition~\ref{prop:joint} proves the two mean limits.
\end{proof}

\section{Concluding remarks}\label{sec:conclusion}
The example shows that finite-time convergence, an $L^2$ absorbing ball uniform in the grid, equilibrium preservation, and a vanishing advective Courant number do not suffice for convergence of long-time statistics. Agreement under successive refinement and observation-time doubling does not supply the missing conclusion: for one fixed analytic initial field, the computed means converge to an explicitly incorrect value. A late-window average remains biased after the transient has passed.

The two-mode calculation identifies the interaction responsible for this behavior. Energy at an increasing wavenumber affects a fixed resolved harmonic through a common normalization. The absorbing estimate controls the total energy, but it does not prevent this transfer of numerical error between modes. Exact transport eliminates the bias while retaining the same diffusion operator, so the construction should not be read as a general indictment of that stencil or of normalization procedures.

The full MHD embedding preserves the same distinction. The absorbing estimate holds for arbitrary initial fields, and finite-time convergence holds for general smooth trajectories. The erroneous statistic is obtained on an invariant aligned-shear subspace of that full scheme. Additional compactness and suitable uniform approximation hypotheses, such as those in~\cite{wang2010,wang}, address an issue that neither the absorbing estimate nor the refinement table can settle by itself.

\appendix
\section{Finite-time convergence away from aligned shear}\label{sec:full}
For a smooth full MHD solution $Z(t)$, $s>3$ and fixed $T$, we show
\begin{equation}
 \max_{n\tau\le T}\norm{Z^n-P_N Z(t_n)}_{H^s}
 \le C_{s,T,Z}(\tau+\delta^2),\qquad Z^0=P_NZ(0).\label{eq:fullestimate}
\end{equation}
The smoothness assumption concerns this error estimate. The absorbing estimate in Proposition~\ref{prop:mhd} holds for all data. All estimates below are on a fixed unit $H^s$ neighborhood of the projected reference trajectory up to first exit.

\paragraph{Transport near a smooth trajectory.}
For one component write $B(v)h=-P_N[((v\mp C\ey)\cdot\nabla)h]$. With input $X$ set $B_0=B(X^\mp)$ and $B_m=B(Y(X)^\mp)$. The raw transport component is $A_X X^\pm$, where
\[
 A_X=I+\tau B_m+\tfrac12\tau^2 B_m B_0 .
\]
The two operators $B$ are skew on $L^2$ with operator norms $O(N)$. Indeed $Y-X$ is $O(\tau)$ in $H^{s-1}$ and $Y$ is bounded in $H^s$ by the inverse inequality and $\tau N=O(1)$. In particular $\norm{B_m-B_0}_{2\to2}=O(\tau N)$. Put $M=I+\tau B_m+\tau^2 B_m^2/2$. Then $M^*M=I+\tau^4B_m^4/4$ and $\norm{A_X-M}_{2\to2}\le C\tau^3N^2$. Since $\tau^4N^4=O(\tau)$, we have $\norm{A_X^*A_X-I}_{2\to2}\le C\tau$. For $\Lambda^s=(I-\Delta)^{s/2}$, the Sobolev commutator estimate gives
$\norm{[\Lambda^s,B(v)]h}_2\le C\norm v_{H^s}\norm h_{H^s}$.
Commuting past the product $B_m B_0$ costs at most $CN\norm h_{H^s}$. Consequently $\norm{A_Xh}_{H^s}\le(1+C\tau)\norm h_{H^s}$.

Put $W=P_N Z(t_n)$, $e=X-W$ and $w=W^\pm$. The midpoint differences satisfy $\norm{Y(X)-Y(W)}_{H^s}\le(1+C\tau N)\norm e_{H^s}$. Applying $(A_X-A_W)$ to the smooth reference $w$ gives a bound $C\tau\norm e_{H^s}$. In the linear term the derivative falls on $w$. In the quadratic term insert $B_m(X)B_0(W)$ between the two products. A derivative falling on a band-limited difference costs $CN$ and carries a coefficient $\tau^2$. The other differentiated factors are smooth reference fields.

\paragraph{Normalization, including vanishing components.}
For $A=A_X$ let $g_A(x)=\norm x_2/\norm{Ax}_2$ for $x\ne0$, and set $g_A(0)=1$. The near-isometry estimate above and the unit-vector argument of Proposition~\ref{prop:good} give
\[
 g_A(x)=1+O(\tau),\qquad |g_A(x)-g_A(w)|\norm w_2\le C\tau\norm{x-w}_2 .
\]
Each projected smooth reference component satisfies $\norm w_{H^{s+2}}\le C_{Z,T}\norm w_2$. To see this for the forced component, at any time when the component vanishes its derivative is precisely the nonzero forcing. Taylor expansion in both norms bounds their ratio near each such time, and compactness handles the rest. An initially zero unforced component stays zero. A nonzero unforced component $h$ solves $h_t=-Dh+B(t)h$ with $D=-\Delta$. For $Q=\norm{\nabla h}_2^2/\norm h_2^2$, skew symmetry gives $(\log\norm h_2^2)'=-2Q$. Pairing $(D-Q)h$ with $-Dh+B(t)h$ and completing the square gives $Q'\le C Q$, since $\norm{B(t)h}_2\le C\norm{\nabla h}_2$. Thus a nonzero component stays nonzero on the window. The norm ratios pass to the projections for large $N$ by a Fourier tail estimate. Skew symmetry and $\norm{B_mw}_2+\norm{B_m B_0 w}_2\le C\norm w_2$ now give $|g_A(w)-1|\le C\tau^2$.

With $x=X^\pm$, decompose the difference from raw reference transport as
\[
 g_A(x)A(x-w)+(g_A(x)-1)Aw+(A_X-A_W)w.
\]
The three estimates above give the pair bound $(1+C\tau)\norm e_{H^s}+C\tau^2$. Diffusion contracts in $H^s$. Its generator symbol differs from that of the Laplacian by at most $C\delta^2|k|^4$, and the forcing defect is $O(\tau^2+\tau\delta^2)$. Taylor expansion of the unnormalized split step at $W$ has defect of the same order, using smooth reference norms to bound Galerkin tails. Iterating
$E_{n+1}\le(1+C\tau)E_n+C\tau(\tau+\delta^2)$, with $E_n=\norm{Z^n-P_N Z(t_n)}_{H^s}$, gives \eqref{eq:fullestimate} and closes the first-exit argument.

\section{The mean on each fixed grid}\label{sec:grid}
For completeness, fix a sufficiently fine grid. Every orbit with $a_N^0\ne0$ satisfies $a_1^n\to b_N$, $|a_N^n|\to\rho_N$. Thus the work above also identifies two distinct iterated limits,
\[
 \lim_{N\to\infty}\lim_{T\to\infty}\avg_N(T)=5/29,\qquad
 \lim_{T\to\infty}\lim_{N\to\infty}\avg_N(T)=1/5 .
\]
Here is a direct verification of the fixed-grid assertion. Write $m_N=d_Nr_N$, $b=b_N$, $h_n=|a_N^n|$, $x_n=a_1^n$, $\Delta=r_N^2-r_1^2$, $P_n=(\lambda_n^{-2}-r_1^2)/\Delta$, and $P_*=(m_N^2-r_1^2)/\Delta$. The recursion for $x_n-b$, the bound $|p|\lambda_n\le d_1$, and the Lipschitz constant $\Delta/(2r_1^3)$ of $P\mapsto(r_1^2+\Delta P)^{-1/2}$ give
\[
 e:=\limsup_{n\to\infty}|x_n-b|/|b|\le K_N\limsup_n|P_n-P_*|,
 \qquad K_N=\frac{d_1\Delta}{2r_1^2(1-d_1)}\longrightarrow\frac12 .
\]
Hence $e<1$ and $l=\liminf|x_n|>0$. Set $u=\limsup |x_n|$. The common normalization cancels in the ratio $|a_j^n|/h_n$, which decays geometrically for $1<j<N$ since $d_jr_j<m_N$. Define $S_n=1+\sum_{1<j<N}|a_j^n/h_n|^2\to1$ and $B_n=r_N^2+\sum_{1<j<N}r_j^2|a_j^n/h_n|^2\to r_N^2$. Then $h_{n+1}=H(|x_n|,h_n;S_n,B_n)$, where
\[
 H(X,h;S,B)=m_Nh\sqrt{(X^2+Sh^2)/(r_1^2 X^2+Bh^2)} .
\]
On a late tail bound this map below with $(X,S,B)=(l-\epsilon,1,r_N^2+\epsilon)$ and above with $(u+\epsilon,1+\epsilon,r_N^2)$. For small $\epsilon$, $H$ increases in $X,h$ and its ratio to $h$ decreases through one at $X\sqrt{(m_N^2-r_1^2)/(B-m_N^2S)}$. Monotone scalar iteration and $\epsilon\downarrow0$ imply $z_*l\le\liminf h_n\le\limsup h_n\le z_*u$ for $z_*=\rho_N/|b|$. Now $P_n=f(h_n/|x_n|)+o(1)$, $P_*=f(z_*)$, where $f(z)=z^2/(1+z^2)$. Since $\sup_{z\ge0}|f(kz)-f(z)|=(k-1)/(k+1)$ for $k\ge1$, using $k=u/l\le(1+e)/(1-e)$ gives $\limsup|P_n-P_*|\le e$. Thus $e\le K_Ne$ forces $e=0$, and the bounds on $h_n$ give the claimed limit. The cutoff phase rotates by $\omega_N=\arg R_N$ each step. Ordinary convergence of the observable suffices for convergence of its time mean.

\paragraph{Rotation on the circle.}
For $s_N=CN\tau=2N^{-1/3}$, Taylor expansion gives
\[
 \omega_N=\arg(1-s_N^2/2+\ii s_N)
 =s_N+s_N^3/6-s_N^5/20+O(s_N^7)
 =2N^{-1/3}+\tfrac43N^{-1}+O(N^{-5/3}).
\]
Thus the angular increment is of order $N\tau$, not $\tau$. One sweep of $\lfloor2\pi/\omega_N\rfloor+1$ points on the circle leaves angular gaps at most $\omega_N$ and samples it to $O(N^{-1/3})$ in Euclidean distance. This finite-sampling statement does not require an irrational rotation.

For the exact step law used here the orbit from \eqref{eq:data} has the entire circle as its $\omega$-limit set on each sufficiently fine grid. In fact the phase advances by the same angle $\theta=\arg R_N$ at every step. To verify irrationality of $\theta/(2\pi)$, put $u=N^{1/3}$. Then $R_N=1-2/u^2+2\ii/u$. A rational rotation would make $R_N/\overline R_N$ a root of unity in $\mathbb Q(\ii,u)$, whose degree is two or six. Such a field has only the roots of unity $\{1,-1,\ii,-\ii\}$. Indeed, if it contained a root of order $q$, it would contain a primitive root of order $L=\operatorname{lcm}(4,q)$. For any multiple of four $L>4$, $4$ divides $\varphi(L)$, which cannot divide the degree of this field. The real and imaginary parts of $R_N$ are nonzero and unequal in absolute value. The exceptional equations would give $u^2=2$ or $u^2-2=\pm2u$, none of whose positive solutions has an integer cube. Thus $R_N/\overline R_N$ takes none of the four listed values. Density of an irrational rotation together with the amplitude limits proves the assertion. The mean calculation above is independent of this arithmetic fact.

\end{document}